\documentclass[11pt,a4paper]{amsart}
\usepackage[T1]{fontenc}
\usepackage{lmodern}
\usepackage{amsmath,amssymb,amsthm,mathtools}
\usepackage[margin=32mm]{geometry}
\usepackage{microtype,booktabs,enumitem}
\usepackage{xcolor}
\usepackage[colorlinks=true,linkcolor=blue!45!black,citecolor=blue!45!black,urlcolor=blue!45!black]{hyperref}

\usepackage{tikz}
\usepackage{tikz-cd}

\setlist[enumerate]{itemsep=3pt,topsep=4pt}
\newtheorem{theorem}{Theorem}[section]
\newtheorem{proposition}[theorem]{Proposition}
\newtheorem{lemma}[theorem]{Lemma}
\newtheorem{corollary}[theorem]{Corollary}
\newtheorem{maintheorem}{Theorem}
\theoremstyle{definition}

\newtheorem{remark}[theorem]{Remark}
\newcommand{\PP}{\mathbb P}

\newcommand{\CC}{\mathbb C}
\newcommand{\Eff}{\overline{\operatorname{Eff}}}
\newcommand{\Bl}{\operatorname{Bl}}
\newcommand{\cO}{\mathcal O}

\newcommand{\F}{\mathcal F}

\DeclareMathOperator{\mult}{mult}

\title[Fiber and linear generation of cycle cones on point blowups]{Fiber and linear generation \\ of cycle cones on point blowups}
\author{Gilberto Bini and Luca Ugaglia}

\address{
Dipartimento di Matematica e Informatica,
Universit\`a degli studi di Palermo,
Via Archirafi 34,
90123 Palermo, Italy}
\email{luca.ugaglia@unipa.it,\, gilberto.bini@unipa.it}


\thanks{The authors have been partially supported by research funds ``FFR'' of the University of Palermo.
Both authors are members of 
INdAM - GNSAGA}

\date{\today}

\begin{document}

\begin{abstract}
Let $X_r^n$ be the blowup of $(\mathbb P^1)^n$ at $r$ very general
points. For $1\leq k<n$ and $r\leq 2^{n-k}$, we prove that
its pseudoeffective cone of $k$-cycles is fiber-generated,
i.e., generated by the classes of strict transforms of
$k$-dimensional coordinate fibers and of $k$-planes in the
exceptional divisors.
Moreover, we show that the cone of surfaces on $X_r^4$ is
fiber-generated if and only if $r\leq5$.
The failure of fiber generation for six points follows from
a general non-nefness criterion for cycle classes, which also
shows that the pseudoeffective cone of surfaces on the blowup
of $\mathbb P^4$ at nine very general points is not linearly
generated, answering a question of Coskun, Lesieutre and Ottem.
\end{abstract}

\maketitle

\section*{Introduction}

The study of cones of effective cycles is a classical topic in
algebraic geometry. Cones of curves and divisors play a central
role in birational geometry, whereas much less is known about
the structure of pseudoeffective cones of cycles of intermediate
dimension.

Several results illustrate the difficulties that arise in higher
codimension. In \cite{DELV}, examples of nef classes that are not
pseudoeffective are constructed on abelian varieties, while in
\cite{FL} various notions of positivity for higher-codimension
classes are investigated. The problem of describing extremal
effective cycles has also been studied in the context of moduli
spaces of curves, where examples of infinitely many extremal
cycles of codimension two are known \cite{CC}.
Even for varieties whose numerical cycle groups are particularly
simple, determining which numerical classes are represented by
effective cycles remains a difficult problem.

Point blowups of projective spaces provide a natural setting
in which to investigate these questions. In \cite{CLO},
the pseudoeffective cones of cycles on the blowup of $\PP^n$
at $r$ very general points are studied, with particular
attention to their polyhedrality and to their generation
by classes of linear spaces. It is shown that the behavior
of these cones depends substantially on the dimension
of the cycles under consideration.
For instance, the cone of curves is linearly generated if and
only if $r\leq 2^n$, whereas for divisors the corresponding
bound is $r\leq n+2$.
For cycles of arbitrary dimension $k$, linear generation
is established for $r\leq 2n-k+1$, while it is shown to fail
for $r\geq 2^{n-k+1}+k$
(see \cite[Proposition~4.1, Corollary~4.2 and
Theorem~4.5]{CLO}).

Questions of a similar nature have subsequently been considered
for blowups of projective spaces along higher-dimensional
linear subspaces. In particular, cones of effective cycles
on blowups along general lines are studied in \cite{PPS}.
A different approach to the study of geometrically distinguished
cycles on point blowups is developed in \cite{BDP}, where
Weyl cycles of codimension two are classified on the blowups
of $\PP^3$ at seven points and of $\PP^4$ at eight points.

A related question concerns the connection between the
polyhedrality of the divisor cone and that of cones of cycles
of other dimensions. The Mori dream space property does not
in general imply polyhedrality of all pseudoeffective cones:
indeed, this can fail even for smooth Fano fourfolds
(see \cite[Example~6.10]{DELV}).
Nevertheless, for point blowups of projective space,
this implication holds, as proved in
\cite[Corollary~4.7]{CLO}.

Point blowups of products of projective lines are closely
related to point blowups of projective space.
In \cite{LM}, a birational map which is an isomorphism
in codimension one is constructed between the blowup
of $(\PP^1)^n$ at $r$ very general points and the blowup
of $\PP^n$ at $n+r-1$ very general points.
While this correspondence relates the birational geometry
of the two varieties at the level of divisors, it does not
directly provide a correspondence between their pseudoeffective
cones of intermediate-dimensional cycles.

Throughout the paper, we denote by
\[
 X_r^n=\Bl_{p_1,\ldots,p_r}(\PP^1)^n
\]
the blowup of $(\PP^1)^n$ at $r$ very general points.
The pseudoeffective cones of cycles on $X_r^n$
are investigated in \cite{BU}.
In this setting, the natural counterpart of linear spaces
in projective space is given by the fibers of the projections
onto products of a smaller number of projective lines.
The cone generated by the classes of their strict transforms
and by exceptional classes is called the \emph{cone of fibers},
and the corresponding notion of generation is called
\emph{fiber generation}.

As in the case of projective space, sharp bounds are known
for curves and divisors: the cone $\Eff_1(X_r^n)$ is
fiber-generated if and only if $r\leq n!$, while
$\Eff_{n-1}(X_r^n)$ is fiber-generated if and only if
$r\leq2$. For arbitrary $k$, it is proved in
\cite[Theorem~3.9 and Proposition~4.1]{BU} that
\[
 \begin{aligned}
 \Eff_k(X_r^n)&\text{ is fiber-generated if }r\leq n-k+1,\\
 \Eff_k(X_r^n)&\text{ is not fiber-generated if }
 r>(n-k+1)!.
 \end{aligned}
\]
For intermediate-dimensional cycles, however, there is
still a considerable gap between these two bounds.

Our first result improves the sufficient condition for
fiber generation by replacing the linear bound with an
exponential one in the codimension.

\begin{maintheorem}\label{thm:fiber}
Let $1\leq k<n$. If $r\leq2^{n-k}$, then
$\Eff_k(X_r^n)$ is fiber-generated.
\end{maintheorem}

The proof is based on a specialization of the centers
to a configuration invariant under a suitable subtorus
of the torus acting on $(\PP^1)^n$.
This allows us to reduce the study of effective cycles
to that of invariant cycles, whose images in $(\PP^1)^n$
have a product structure. The resulting reduction to
blowups of lower-dimensional products makes it possible
to proceed by induction.

The theorem improves the bound of \cite{BU} whenever
$n-k\geq2$. In particular, it establishes fiber generation
for cycles of codimension two on $X_r^n$ when $r\leq4$,
recovering \cite[Proposition~4.2]{BU} in dimension four
and answering affirmatively the part of
\cite[Question~4.3]{BU} concerning $n\geq5$.
It also gives, for instance, fiber generation for
surfaces on $X_8^5$.

Fourfolds are the first varieties on which cycles of
intermediate dimension occur.
For $X_r^4$, the results of \cite{BU} establish fiber
generation for $r\leq4$ and its failure for $r\geq7$,
leaving open precisely the cases $r=5$ and $r=6$.
Our next two results settle both cases.

\begin{maintheorem}\label{thm:five-fiber}
The cone $\Eff_2(X_5^4)$ is fiber-generated.
\end{maintheorem}

The equivariant specialization used in the proof of
Theorem~\ref{thm:fiber} does not extend directly to
this case. However, by the specialization principle,
it suffices to establish fiber generation for a suitably
chosen configuration of five points.
We construct such a configuration using two twisted
cubics in the ambient space of a Segre quadric.
For this configuration, we use the characterization of
fiber generation in terms of the nefness of a numerical
class established in \cite[Lemma~3.2]{BU}
(see Lemma~\ref{lem:nef}).
More precisely, on the blowup at these five points
we construct a two-dimensional family of surfaces of numerical class
\[
 Q_5=\sum_{i<j}H_{\{i,j\}}
      -\sum_{\nu=1}^5 E_{\nu,2}.
\]
Here $H_{\{i,j\}}$ denotes the class of a general fiber of the
projection onto factors $i,j$, and $E_{\nu,2}$ the class of a plane
in the exceptional divisor over the $\nu$th point.
The main difficulty is to control the incidence of
the members of this family with an arbitrary surface.
By relating the family to two projections of a smooth
cubic surface, we prove that $Q_5$ is nef.

Together, Theorems~\ref{thm:fiber} and \ref{thm:five-fiber}
give an affirmative answer to \cite[Question~4.3]{BU}.
They also imply that all pseudoeffective cones of cycles on
$X_r^n$ are rational polyhedral whenever $X_r^n$ is a Mori
dream space. Indeed, as explained at the end of \cite{BU},
the only cases left to check are those of surfaces for $n=4$,
$r=5$ and of codimension-two cycles for $n\geq5$, $r=4$.

Having established fiber generation for five points,
it is natural to ask whether this result extends to
six points. The following theorem shows that it does not.

\begin{maintheorem}\label{thm:six-fiber}
The cone $\Eff_2(X_6^4)$ is not fiber-generated.
\end{maintheorem}

To prove Theorem~\ref{thm:six-fiber}, we establish a criterion
for the non-nefness of codimension-$k$ classes on point blowups
of smooth projective varieties. We construct an effective
$k$-cycle with negative intersection against the given class
by studying linear systems on the strict transform of an integral
$(k+1)$-dimensional subvariety. In the case of six points in
$(\PP^1)^4$, we take this subvariety to be a component of a
divisor of multidegree $(2,2,2,2)$ with prescribed multiplicities.

Combining the three theorems, we obtain the sharp
characterization
\[
 \Eff_2(X_r^4)\text{ is fiber-generated}
 \quad\Longleftrightarrow\quad r\leq5.
\]
It should be noted that failure of fiber generation
does not imply failure of polyhedrality. Our results
do not determine whether $\Eff_2(X_6^4)$ is polyhedral.

For surfaces on point blowups of $\PP^4$, linear generation
is established in \cite[Theorem~4.6]{CLO} for at most eight
points, while the case of nine points is left open
(see \cite[Question~4.9]{CLO}).

As a further application of our criterion, we prove
in Corollary~\ref{cor:nine-points} that the
pseudoeffective cone of surfaces on the blowup of
$\PP^4$ at $r$ very general points is linearly
generated if and only if $r\leq8$.
This gives a negative answer not only to
\cite[Question~4.9]{CLO}, but also to the more
general \cite[Question~4.3]{CLO}, concerning the
sharpness of the bound $r<2^{n-k+1}+k$.

The paper is organized as follows.
Section~\ref{sec:setup} recalls the numerical
description of the fiber cone and the specialization
principle. In Section~\ref{sec:proof} we prove
Theorem~\ref{thm:fiber}.
Section~\ref{sec:five} is devoted to the geometry
of surfaces on the five-point fourfold and to
the proof of Theorem~\ref{thm:five-fiber}.
Finally, in Section~\ref{sec:six} we establish
the non-nefness criterion and apply it to the
blowups of $(\PP^1)^4$ and $\PP^4$, proving
Theorem~\ref{thm:six-fiber} and
Corollary~\ref{cor:nine-points}.

\paragraph{\textbf{AI disclosure}}
ChatGPT (OpenAI) was used to explore possible extensions of
previous work, investigate proof strategies, and refine the
exposition. The authors subsequently developed these ideas
within a systematic framework, leading to the formulation
and proof of more general results.
The authors take full responsibility for the mathematical
content and conclusions of the manuscript.

\section{Fiber cones and specialization}\label{sec:setup}
We work over $\CC$ and take numerical classes with real coefficients.
For a smooth projective variety $Y$, we write $N_k(Y)$ and $N^k(Y)$
for the spaces of numerical classes of dimension $k$ and codimension
$k$, respectively. A class in $N^k(Y)$ is nef if it has nonnegative
intersection with every integral $k$-dimensional subvariety of $Y$.
We write $\Eff_k(Y)$ for the closed cone generated by effective
$k$-cycles in $N_k(Y)$.

For an ordered configuration $\Gamma=(p_1,\ldots,p_r)$ of $r\geq1$
distinct points of $(\PP^1)^n$, write
$X_\Gamma^n=\Bl_{p_1,\ldots,p_r}(\PP^1)^n$.
We reserve $X_r^n$ for the case of very general points.
For $I\subseteq\{1,\ldots,n\}$, let $H_I$ denote the
numerical class of a fiber of the projection
\[
(\PP^1)^n\longrightarrow\prod_{j\in I}\PP^1.
\]
Thus the coordinates indexed by $I$ are fixed, and the fiber
has dimension $n-|I|$. In particular, the $k$-dimensional
fiber classes are the $H_I$ with $|I|=n-k$.
When $I=\{i\}$, we write $H_i=H_{\{i\}}$ for the
corresponding divisor class; hence, for distinct $i,j$,
$H_iH_j=H_{\{i,j\}}$ in the numerical ring.
For each center $p_i$, let $E_i\simeq\PP^{n-1}$ be the
exceptional divisor, and let $E_{i,k}$ be the numerical
class of a $k$-plane in $E_i$.
We also write $H_I$ for its pullback to $X_\Gamma^n$.
For $1\leq k<n$, the classes $H_I$ with $|I|=n-k$,
together with $E_{1,k},\ldots,E_{r,k}$, form a basis of
$N_k(X_\Gamma^n)$. We use these bases to identify numerical
classes on the various blowups.

The intersection pairing between the bases of $N_k(X_\Gamma^n)$
and $N_{n-k}(X_\Gamma^n)$ is given by
\begin{equation}\label{eq:intersection}
 \begin{aligned}
 H_I\cdot H_J&=\delta_{J,I^c},\\
 H_I\cdot E_{j,n-k}&=E_{i,k}\cdot H_J=0,\\
 E_{i,k}\cdot E_{j,n-k}&=-\delta_{ij},
 \end{aligned}
\end{equation}
where $|I|=n-k$, $|J|=k$ and $I^c$ denotes the
complement of $I$.
The last equality holds more generally for the blowup
of any smooth $n$-dimensional variety at distinct points,
since the normal bundle of each exceptional divisor
is $\cO_{\PP^{n-1}}(-1)$.

Throughout the paper, when no confusion can arise,
we use the same notation for a cycle and its numerical class.
For a subvariety $V$, we set $\mult_p V=0$ if $p\notin V$.

Following~\cite{BU}, define the \emph{cone of fibers}
\[
\F_k(X_\Gamma^n)
=\left\langle
E_{i,k},\ H_I-E_{i,k}:
|I|=n-k,\ 1\leq i\leq r
\right\rangle.
\]
Here $\langle\cdot\rangle$ denotes the closed convex cone
generated by the displayed classes. The classes $H_I$ also
belong to this cone, since
$H_I=(H_I-E_{i,k})+E_{i,k}$.
The displayed generators are effective for any configuration.
Indeed, for a fiber of class $H_I$ through $p_i$, let $J$
be the set of indices of the centers contained in the fiber.
Then
\[
 H_I-E_{i,k}
 =\left(H_I-\sum_{j\in J}E_{j,k}\right)
 +\sum_{j\in J\setminus\{i\}}E_{j,k},
\]
where the first summand is the class of the strict transform
of the fiber and the second is effective.
For any $\Gamma$, we say that $\Eff_k(X_\Gamma^n)$
is \emph{fiber-generated} if it equals $\F_k(X_\Gamma^n)$.

\begin{lemma}\label{lem:specialization}
For any configuration $\Gamma$ of $r$ distinct points
and every $1\leq k<n$, we have
\[
\Eff_k(X_r^n)\subseteq\Eff_k(X_\Gamma^n).
\]
If $\Eff_k(X_\Gamma^n)=\F_k(X_\Gamma^n)$ for one
special configuration, then the same equality holds
for very general centers.
\end{lemma}
\begin{proof}
The first assertion follows from the same
semicontinuity argument as in
\cite[Corollary~2.5]{CLO}, which applies verbatim
to blowups of $(\PP^1)^n$.

The second assertion follows from the inclusions
\[
 \F_k(X_r^n)\subseteq\Eff_k(X_r^n)
 \subseteq\Eff_k(X_\Gamma^n)
 =\F_k(X_\Gamma^n)=\F_k(X_r^n),
\]
where the last equality holds under the numerical
identifications introduced above.
\end{proof}

We also recall the following characterization of fiber
generation in terms of nefness, proved in
\cite[Lemma~3.2]{BU} for arbitrary configurations
of distinct points.

\begin{lemma}\label{lem:nef}
Let $\Gamma$ be a configuration of $r$ distinct points
of $(\PP^1)^n$. For every $1\leq k\leq n-1$, the cone
$\Eff_k(X_\Gamma^n)$ is fiber-generated if and only if
the class
\[
 \sum_{|I|=k}H_I-\sum_{i=1}^r E_{i,n-k}
\]
is nef.
\end{lemma}

For $n=4$ and $k=2$, we denote the class in Lemma~\ref{lem:nef} by
\[
 Q_r=\sum_{|I|=2}H_I-\sum_{i=1}^r E_{i,2}.
\]

\section{Proof of Theorem~\ref{thm:fiber}}\label{sec:proof}

The proof combines the specialization principle with an
inductive argument. We choose a configuration of points
fixed by a subtorus of the standard torus of $(\PP^1)^n$.
By considering invariant cycles under this action, we
reduce the problem to fiber generation on blowups of
products of fewer projective lines.

\begin{proof}
We argue by induction on $n$. The statement is vacuous
for $n=1$. Put $d=n-k$ and write
\[
(\PP^1)^n=(\PP^1)^k\times(\PP^1)^d.
\]
Since $r\leq2^d$, we can choose $r$ distinct fixed
points $z_i$ of the standard torus
$T=(\CC^*)^d$ on $(\PP^1)^d$. Specialize the
centers to
\[
p_i=(q_i,z_i),\qquad 1\leq i\leq r,
\]
where the $q_i\in(\PP^1)^k$ are very general.
In particular, their projections onto each of
the $k$ factors are pairwise distinct. Denote
the special configuration by $\Gamma$.
By Lemmas~\ref{lem:specialization} and \ref{lem:nef},
it suffices to prove that the class
\[
 Q=\sum_{|I|=k}H_I-\sum_{i=1}^r E_{i,n-k}
\]
is nef on $X_\Gamma^n$.

The torus $T$ acts trivially on $(\PP^1)^k$
and in the standard way on $(\PP^1)^d$.
It fixes every $p_i$, so its action lifts
to $X_\Gamma^n$.
By the Borel fixed point theorem applied to the Chow
variety, every effective cycle on $X_\Gamma^n$ is
numerically equivalent to an effective $T$-invariant
cycle (see also \cite{FMSS}). Since $T$ is connected,
every irreducible component of such a cycle is
$T$-invariant.

Let $W\subset X_\Gamma^n$ be an irreducible
$T$-invariant $k$-dimensional component not contained
in an exceptional divisor, and let
$V\subset(\PP^1)^k\times(\PP^1)^d$
be its image. We claim that
\[
V=Z\times F,
\]
where $Z\subseteq(\PP^1)^k$ is irreducible and
$F\subseteq(\PP^1)^d$ is a coordinate fiber
whose fixed coordinates are torus-fixed points.
Indeed, the image $F$ of $V$ under the projection
onto $(\PP^1)^d$ is closed, irreducible, and
$T$-invariant. The standard torus on $(\PP^1)^d$
has finitely many orbits (three in each factor),
so $F$ is the closure of one of these orbits.
Thus each factor of $F$ is either $\PP^1$ or one
of the two fixed points. If $O\subset F$ is its
dense $T$-orbit and $z\in O$, set
\[
Z=\{x\in(\PP^1)^k:(x,z)\in V\}.
\]
The invariance of $V$ and transitivity on $O$ give
\[
V\cap\bigl((\PP^1)^k\times O\bigr)=Z\times O,
\]
whose closure is $Z\times F$. This proves the claim.

Put $u=\dim Z$ and $v=\dim F$, so that $u+v=k$.
Let
\[
J=\{i:z_i\in F\}\subseteq\{1,\dots,r\}.
\]
The fiber $F$ contains exactly $2^v$ torus-fixed points,
since each of its fixed coordinates is torus-fixed.
Since the $z_i$ are distinct, we have
\[
|J|\leq2^v=2^{k-u}.
\]

If $J$ is empty, the class of $W$
is a nonnegative combination of the $H_I$, since $V$ avoids
all the centers and effective classes on $(\PP^1)^n$ are
generated by coordinate fibers. Hence $Q\cdot W\geq0$
by \eqref{eq:intersection}. We may thus assume $J\ne\varnothing$.

Suppose first that $0<u<k$. Consider the blowup
\[
\Bl_{\{q_i:i\in J\}}(\PP^1)^k.
\]
The centers are very general in $(\PP^1)^k$,
and the induction hypothesis applies to the
cone of $u$-cycles on this blowup, because
$|J|\leq2^{k-u}$.

Write the numerical class of $Z$ in $(\PP^1)^k$ as
\[
 [Z]=\sum_{|I'|=k-u}a_{I'}H_{I'},
\]
where $I'\subseteq\{1,\ldots,k\}$. By the induction
hypothesis, Lemma~\ref{lem:nef} and \eqref{eq:intersection}
give
\[
 \sum_{|I'|=k-u}a_{I'}-\sum_{i\in J}\mult_{q_i}Z\geq0.
\]
Taking the product with the coordinate fiber $F$ preserves
the sum of the fiber coefficients, since the product of a
coordinate fiber of $(\PP^1)^k$ with $F$ is a coordinate
fiber of $(\PP^1)^n$. As $F$ is smooth, we also have
$\mult_{p_i}(Z\times F)=\mult_{q_i}Z$ for $i\in J$,
and $Z\times F$ contains no center with index outside $J$.
Applying \eqref{eq:intersection} to the strict transform
$W$ of $Z\times F$, we obtain
\[
 Q\cdot W=\sum_{|I'|=k-u}a_{I'}-\sum_{i\in J}\mult_{q_i}Z\geq0.
\]

If $u=k$, then $v=0$ and
$Z=(\PP^1)^k$; the product $Z\times F$
contains at most one center, since $F$
is a single fixed point of $(\PP^1)^d$.
If $u=0$, then $Z$ is a point of
$(\PP^1)^k$ and contains at most one
of the $q_i$. In either case, the strict
transform has class $H_I$ or
$H_I-E_{i,k}$ for some $I$ and $i$,
and both classes have nonnegative intersection with $Q$
by \eqref{eq:intersection}.
The same holds for components contained in exceptional
divisors, whose classes are positive multiples of $E_{i,k}$.

Thus $Q$ is nef, and Lemma~\ref{lem:nef} gives
$\Eff_k(X_\Gamma^n)=\F_k(X_\Gamma^n)$.
Lemma~\ref{lem:specialization} now gives the same
equality for very general points.
\end{proof}

\section{The pseudoeffective cone of surfaces on
\texorpdfstring{$X_5^4$}{X\textunderscore 5\textasciicircum 4}}
\label{sec:five}

Theorem~\ref{thm:fiber} establishes fiber generation for surfaces
on $X_r^4$ when $r\leq4$. To treat the case of five points, we
construct a configuration $\Gamma$ of five points such that the
class $Q_5$ is nef on $X=X_\Gamma^4$. By Lemma~\ref{lem:nef} and
Lemma~\ref{lem:specialization}, this proves fiber generation
for very general points.

The nefness of $Q_5$ is proved by means of a two-dimensional family
of smooth surfaces $S_t\subset X$ of class $Q_5$, parametrized by an
open subset of a smooth cubic surface. The geometry of the cubic
surface allows us to show that a general member of the family meets
any given integral surface properly, apart from two cases that can be
handled directly by the intersection pairing.

\subsection{Construction of the configuration}

Write $Y=\PP^1_x\times\PP^1_y\times\PP^1_z\times\PP^1_w$,
with the factors numbered in this order, and set
$\Sigma=\PP^1_x\times\PP^1_y$.

Del Pezzo surfaces of degree five provide a natural
construction of surfaces in $Y$.
Indeed, if $c,c',c''\in\Sigma$ are general points,
the two projections of $\Sigma$, together with the
pencils of $(1,1)$-curves through $\{c,c'\}$ and through
$\{c,c''\}$, define an embedding of
$\Bl_{c,c',c''}\Sigma$ into $Y$ whose image has
numerical class
\[
 \sum_{i<j}H_{\{i,j\}}.
\]
For the embedding of del Pezzo surfaces of degree five
into $(\PP^1)^4$ via four of their five conic bundle
structures, see \cite[Theorem~5.1]{BC}.

Rather than prescribing five general points of $Y$,
we choose a configuration for which a family of such
surfaces can be constructed as residual surfaces in
complete intersections.
Let $f$ and $g$ be trilinear forms on $\Sigma\times\PP^1_z$
and $\Sigma\times\PP^1_w$, respectively.
We use the same letters for their pullbacks to $Y$.
The corresponding divisors have classes $H_1+H_2+H_3$
and $H_1+H_2+H_4$.
Their intersection, when proper, has class
\[
 (H_1+H_2+H_3)(H_1+H_2+H_4)
 =\sum_{i<j}H_{\{i,j\}}+H_{\{1,2\}}.
\]
Since $H_{\{1,2\}}$ is the class of a fiber of
$Y\to\Sigma$, we seek
pairs $(f,g)$ whose zero loci intersect in such a fiber and in an
integral residual surface, both of multiplicity one.

Fix five general points $c_1,\ldots,c_5\in\Sigma$ and let
\[
 \rho\colon B=\Bl_{c_1,\ldots,c_5}\Sigma\longrightarrow\Sigma.
\]
Then $B$ is a smooth del Pezzo surface of degree three. We denote by
$\PP^3_B$ the ambient space of its anticanonical embedding, in which
$B$ is a smooth cubic surface, and by $\PP^3_{\Sigma}$ the ambient
space of the Segre embedding of $\Sigma$.
Choose general points $a,b\in B$ and let $C_a,C_b\subset\PP^3_{\Sigma}$
be the twisted cubics through $c_1,\ldots,c_5,\rho(a)$ and through
$c_1,\ldots,c_5,\rho(b)$, respectively. These cubics exist and are
unique, since in each case the six points are in linear general
position (see \cite[Theorem~1.18]{Har}).
Neither cubic is contained in $\Sigma$. Indeed, a twisted
cubic contained in $\Sigma$ has bidegree $(1,2)$ or $(2,1)$.
Both linear systems have dimension five, so neither contains
a curve through six general points of $\Sigma$.
By B\'ezout's theorem,
\[
 C_a\cap\Sigma=\{c_1,\ldots,c_5,\rho(a)\},\qquad
 C_b\cap\Sigma=\{c_1,\ldots,c_5,\rho(b)\},
\]
both intersections being reduced.

Fix isomorphisms $C_a\simeq\PP^1_z$ and $C_b\simeq\PP^1_w$, and
denote by $z_\nu\in\PP^1_z$ and $w_\nu\in\PP^1_w$ the points
corresponding to $c_\nu$, for $1\leq \nu\leq 5$. Let $\beta\colon X\to Y$ be the blowup of
the five points
\[
 p_\nu=(c_\nu,z_\nu,w_\nu),\qquad 1\leq\nu\leq5,
\]
so that $X=X_\Gamma^4$ for $\Gamma=(p_1,\ldots,p_5)$. 
The projections of the $p_\nu$ onto each of the first
two factors are pairwise distinct by generality of the
$c_\nu$. The same holds for the last two factors by
the chosen isomorphisms $C_a\simeq\PP^1_z$ and
$C_b\simeq\PP^1_w$.

Use homogeneous coordinates $(\zeta_0:\zeta_1)$ on $\PP^1_z$
and $(\omega_0:\omega_1)$ on $\PP^1_w$.
Choose coordinates $X_0,\ldots,X_3$ on $\PP^3_{\Sigma}$ in which
the isomorphism $\PP^1_z\simeq C_a$ is
\[
 (\zeta_0:\zeta_1)\longmapsto(\zeta_0^3:\zeta_0^2\zeta_1:\zeta_0\zeta_1^2:\zeta_1^3).
\]
Let $V_z\subset H^0(\Sigma\times\PP^1_z,\cO(1,1,1))$
be the three-dimensional space spanned by the restrictions of
\[
 \zeta_0X_1-\zeta_1X_0,\qquad
 \zeta_0X_2-\zeta_1X_1,\qquad
 \zeta_0X_3-\zeta_1X_2.
\]
For each $(\zeta_0:\zeta_1)\in\PP^1_z$, these are three
independent linear equations in the $X_i$, whose
unique solution in $\PP^3_{\Sigma}$ is
\[
 (X_0:X_1:X_2:X_3)
 =(\zeta_0^3:\zeta_0^2\zeta_1:\zeta_0\zeta_1^2:\zeta_1^3).
\]
Thus their common zero scheme in
$\PP^3_{\Sigma}\times\PP^1_z$ is the graph of
the parametrization.
Hence the base scheme of $V_z$ is the intersection of this graph
with $\Sigma\times\PP^1_z$. It consists of six reduced points
corresponding to the points of $C_a\cap\Sigma$, among which are the
points $(c_\nu,z_\nu)$. Define $V_w$ analogously using $C_b$.

The following lemma relates the forms vanishing on a given fiber to
projections of the cubic surface $B$.

\begin{lemma}\label{lem:projection}
For each $c\in\Sigma\setminus C_a$, there is a unique
member of $\PP(V_z)$ vanishing identically on
$\{c\}\times\PP^1_z$. This defines a map
\[
 \varphi_a\colon\Sigma\setminus C_a\longrightarrow\PP(V_z).
\]
Up to a projective identification of the target planes,
the rational map $\varphi_a\circ\rho$ agrees with the projection
of $B\subset\PP^3_B$ from $a$.
The analogous statements hold for the map
$\varphi_b\colon\Sigma\setminus C_b\longrightarrow\PP(V_w)$
and the projection from $b$.
\end{lemma}
\begin{proof}
With respect to the three displayed generators of $V_z$,
the coefficient vectors of the forms vanishing identically on
$\{c\}\times\PP^1_z$ constitute the kernel at $c$ of the matrix
\[
 \begin{pmatrix}
 X_0&X_1&X_2\\
 X_1&X_2&X_3
 \end{pmatrix}.
\]
Its maximal minors generate the ideal of $C_a$. Hence the kernel
is one-dimensional for $c\notin C_a$, and $\varphi_a$ is given
by the three signed maximal minors.

Their restrictions to $\Sigma$ are linearly independent. Indeed,
a nonzero combination vanishing on $\Sigma$ would be a quadric
containing both $C_a$ and $\Sigma$, hence a multiple of the equation
of $\Sigma$, and $C_a$ would be contained in $\Sigma$.
These restrictions are forms of bidegree $(2,2)$ vanishing at
$c_1,\ldots,c_5$ and $\rho(a)$. Since the anticanonical system
of $B$ is given by the $(2,2)$-curves on $\Sigma$ through
$c_1,\ldots,c_5$, these three forms induce a basis of
$H^0(B,\mathcal I_a(-K_B))$. This is precisely the space of
hyperplane sections through $a$ in the anticanonical embedding,
so the resulting map is projection from $a$.
The argument for $V_w$ is identical.
\end{proof}

\subsection{A family of surfaces of class
\texorpdfstring{$Q_5$}{Q\textunderscore 5}}

The following elementary observation on fiber products
of blowups will be used to describe the residual surfaces
in our construction.

\begin{lemma}\label{lem:fiber-product}
Let $S$ be a smooth integral surface and let $p,q,r\in S$
be three distinct points. Set
\[
 S_1=\Bl_{p,q}S,\qquad S_2=\Bl_{p,r}S,
\]
and denote by $E_1\subset S_1$ and $E_2\subset S_2$
the exceptional curves over $p$.
Let $\pi\colon S_1\times_S S_2\to S$ be the natural
projection.
Then the fiber product $S_1\times_S S_2$ has precisely
two irreducible components, both of multiplicity one,
namely $E_1\times E_2$ and a surface $R$ such that
$\pi|_R\colon R\to S$ is the blowup of $S$ at $p,q,r$.
\end{lemma}

\begin{proof}
Set $\widetilde S=\Bl_{p,q,r}S$.
Contracting the exceptional curves over $r$ and $q$,
respectively, gives two morphisms
\[
 \widetilde S\longrightarrow S_1,\qquad
 \widetilde S\longrightarrow S_2
\]
over $S$. By the universal property of the fiber
product, these induce a morphism
\[
 \varphi\colon\widetilde S\longrightarrow S_1\times_S S_2
\]
such that $\pi\circ\varphi$ is the blowup of $S$
at $p,q,r$.
We claim that $\varphi$ is a closed immersion.
This can be checked locally over $S$.

Over $S\setminus\{p,r\}$, the morphism $S_2\to S$
is an isomorphism. Hence the first projection
$S_1\times_S S_2\to S_1$ is an isomorphism over
this open subset. The same holds for the morphism
$\widetilde S\to S_1$, since it contracts only the
exceptional curve over $r$.
Thus $\varphi$ is an isomorphism over
$S\setminus\{p,r\}$.
Exchanging the roles of $S_1$ and $S_2$, we obtain
that $\varphi$ is also an isomorphism over
$S\setminus\{p,q\}$.

Over $W=S\setminus\{q,r\}$, all three blowups restrict
to $\widetilde W=\Bl_p W$, and $\varphi$ restricts
to the diagonal morphism
\[
 \widetilde W\longrightarrow
 \widetilde W\times_W\widetilde W,\qquad
 x\longmapsto(x,x).
\]
This is a closed immersion, since the blowup
$\widetilde W\to W$ is separated.
The claim follows, as the three open subsets cover $S$.

Consequently, $\varphi$ identifies $\widetilde S$
with the closed integral surface
\[
 R:=\varphi(\widetilde S)\subset S_1\times_S S_2,
\]
and $\pi|_R\colon R\to S$ is the blowup of $S$
at $p,q,r$.

Let $\xi\in S_1\times_S S_2$.
If $\pi(\xi)\neq p$, then $\pi(\xi)$ belongs to one of
the two open subsets $S\setminus\{p,r\}$ and
$S\setminus\{p,q\}$ over which $\varphi$ is an
isomorphism. Hence $\xi$ belongs to the image of
$\varphi$, namely $R$.
If $\pi(\xi)=p$, then
\[
 \xi\in\pi^{-1}(p)=E_1\times E_2.
\]
We conclude that, set-theoretically,
\[
 S_1\times_S S_2=R\cup(E_1\times E_2).
\]
These are two distinct closed integral surfaces,
so they are precisely the irreducible components
of the fiber product.

Over $S\setminus\{p\}$, the fiber product is isomorphic
to an open subset of $\widetilde S$ and is therefore
reduced. Hence the component $R$ has multiplicity one.
To compute the multiplicity of $E_1\times E_2$,
let $A=\cO_{S,p}$ and choose regular parameters
$x,y$ in $A$.
The affine charts of the two blowups given by
\[
 y=xu,\qquad y=xv
\]
yield a chart of the fiber product with coordinate ring
\[
 \frac{A[u,v]}{(y-xu,y-xv)}
 =
 \frac{A[u,v]}{(y-xu,x(u-v))}.
\]
In this chart, $E_1\times E_2$ is defined by $x=0$
and $R$ by $u=v$.
At the generic point of $E_1\times E_2$, the element
$u-v$ is invertible, so the defining ideal reduces
to $(x,y)$.
Thus the fiber product is generically reduced along
$E_1\times E_2$, which therefore has multiplicity one.
\end{proof}

We now return to the cubic surface $B$ and the points
$a,b$ chosen in the preceding subsection.
By generality of $a$ and $b$, the line $\overline{ab}$
meets $B$ transversely and avoids all the lines on $B$.
Let $u$ be its third point of intersection with $B$,
so that
\[
 \overline{ab}\cap B=\{a,b,u\}.
\]
Let $U\subset B\setminus\{a,b\}$ be the set of points
$t$ lying on no line contained in $B$ and such that
both $\overline{at}$ and $\overline{bt}$ meet $B$
transversely and avoid the exceptional curves of $\rho$.
It is open in $B$ and contains $u$, since
$\overline{au}=\overline{bu}=\overline{ab}$.

For $t\in U$ write
\[
 \overline{at}\cap B=\{a,t,t'\},\qquad
 \overline{bt}\cap B=\{b,t,t''\}.
\]
Recall that $\rho$ is the blowup of $\Sigma$ at
$c_1,\ldots,c_5$. Since none of the points $t,t',t''$
lies on an exceptional curve of $\rho$, their images
are distinct from $c_1,\ldots,c_5$.
Moreover, $t\notin\{a,b\}$, so
$\rho(t)\notin\{\rho(a),\rho(b)\}$.
By the description of $C_a\cap\Sigma$ and
$C_b\cap\Sigma$ above, we have
$\rho(t)\notin C_a\cup C_b$.
We may therefore define
\begin{equation}\label{eq:forms}
 [f_t]=\varphi_a(\rho(t))\in\PP(V_z),\qquad
 [g_t]=\varphi_b(\rho(t))\in\PP(V_w).
\end{equation}
By Lemma~\ref{lem:projection}, these are the images
of $t$ under the projections from $a$ and $b$,
respectively.

\begin{lemma}\label{lem:surface-family}
Let $t\in U$, and put
$F_t=\{\rho(t)\}\times\PP^1_z\times\PP^1_w$.
\begin{enumerate}[label=\textup{(\roman*)}]
\item The scheme $V(f_t,g_t)\subset Y$ has two irreducible
components, the fiber $F_t$ and an integral surface $R_t$,
both of multiplicity one.
\item The surface $R_t$ is smooth, and the projection
$R_t\to\Sigma$ is the blowup of the three distinct points
$\rho(t),\rho(t'),\rho(t'')$.
\item The surface $R_t$ contains $p_1,\ldots,p_5$, and its
strict transform $S_t\subset X$ is a smooth rational
surface of class $Q_5$.
\end{enumerate}
\end{lemma}

\begin{proof}
Let $D_z\subset\Sigma\times\PP^1_z$ and
$D_w\subset\Sigma\times\PP^1_w$ be the surfaces
defined by $f_t$ and $g_t$, respectively.
Under the natural identification
\[
 Y=(\Sigma\times\PP^1_z)\times_\Sigma
   (\Sigma\times\PP^1_w),
\]
we have
\[
 V(f_t,g_t)=D_z\times_\Sigma D_w.
\]
We first describe the two projections
$D_z\to\Sigma$ and $D_w\to\Sigma$ in order to apply
Lemma~\ref{lem:fiber-product}.

We check that the points $\rho(t),\rho(t')$
and $\rho(t'')$ are distinct. By transversality,
$t'\neq t$ and $t''\neq t$.
If the two secants are distinct, they meet only at $t$,
so $t'\neq t''$.
If they coincide, then $t=u$, $t'=b$ and $t''=a$.
Since none of these points lies on an exceptional
curve of $\rho$, their images are distinct.

Write
\[
 f_t=\zeta_0\alpha_{t,0}-\zeta_1\alpha_{t,1},\qquad
 g_t=\omega_0\gamma_{t,0}-\omega_1\gamma_{t,1},
\]
where the four coefficients have bidegree $(1,1)$
on $\Sigma$.
We claim that, scheme-theoretically,
\[
 \begin{aligned}
 V(\alpha_{t,0},\alpha_{t,1})&=\{\rho(t),\rho(t')\},\\
 V(\gamma_{t,0},\gamma_{t,1})&=\{\rho(t),\rho(t'')\}.
 \end{aligned}
\]
Indeed, the forms $\alpha_{t,0},\alpha_{t,1}$ vanish
simultaneously at $c\in\Sigma$ if and only if $f_t$
vanishes identically on $\{c\}\times\PP^1_z$.
For $c\in\Sigma\setminus C_a$, Lemma~\ref{lem:projection}
and \eqref{eq:forms} give
\[
 \alpha_{t,0}(c)=\alpha_{t,1}(c)=0
 \quad\Longleftrightarrow\quad
 \varphi_a(c)=\varphi_a(\rho(t))
 \quad\Longleftrightarrow\quad
 \rho^{-1}(c)\in\overline{at}.
\]
Thus the common zeros of $\alpha_{t,0},\alpha_{t,1}$ outside
the finite set $C_a\cap\Sigma$ are precisely
$\rho(t)$ and $\rho(t')$.
In particular, the two forms have no common curve.
Since $(1,1)^2=2$ and $\rho(t)\neq\rho(t')$,
these are their only common zeros and both are reduced.
The same argument applies to $\gamma_{t,0},\gamma_{t,1}$,
proving the claim.

By the standard description of the blowup of a
complete intersection (see \cite[Proposition~IV-25]{EH}),
we obtain
\[
 D_z\simeq\Bl_{\rho(t),\rho(t')}\Sigma,\qquad
 D_w\simeq\Bl_{\rho(t),\rho(t'')}\Sigma.
\]

Lemma~\ref{lem:fiber-product} now gives (i) and (ii),
since the product of the two exceptional curves
over $\rho(t)$ is precisely
\[
 \{\rho(t)\}\times\PP^1_z\times\PP^1_w=F_t.
\]
Since the two divisors intersect properly, we have
\[
 \begin{aligned}
 [R_t]
 &=[V(f_t,g_t)]-[F_t]\\
 &=(H_1+H_2+H_3)(H_1+H_2+H_4)-H_{\{1,2\}}\\
 &=\sum_{i<j}H_{\{i,j\}}.
 \end{aligned}
\]
Each $p_\nu$ lies on $V(f_t,g_t)$, since
$(c_\nu,z_\nu)$ and $(c_\nu,w_\nu)$ are base points
of $V_z$ and $V_w$, respectively.
Moreover, $p_\nu\notin F_t$, since
$c_\nu\neq\rho(t)$.
Thus $R_t$ contains all five points.

As $R_t$ is smooth and rational, its strict transform
$S_t$ is smooth and rational, with numerical class
\[
 [S_t]=\beta^*[R_t]-\sum_{\nu=1}^5E_{\nu,2}=Q_5.
\]
This proves (iii).
\end{proof}

\begin{remark}
The points $\rho(t),\rho(t'),\rho(t'')$ vary
algebraically with $t$ and define three disjoint
sections of $\Sigma\times U\to U$.
The construction above can therefore be performed
relatively over $U$, yielding an algebraic family
of surfaces $R_t\subset Y$.
Blowing up the five disjoint sections corresponding
to $p_1,\ldots,p_5$ gives the algebraic family
of surfaces $S_t\subset X$.
\end{remark}

If we denote by $p\colon Y\to\Sigma$ the projection onto the first
two factors, the construction can be summarized by the
following commutative diagram.
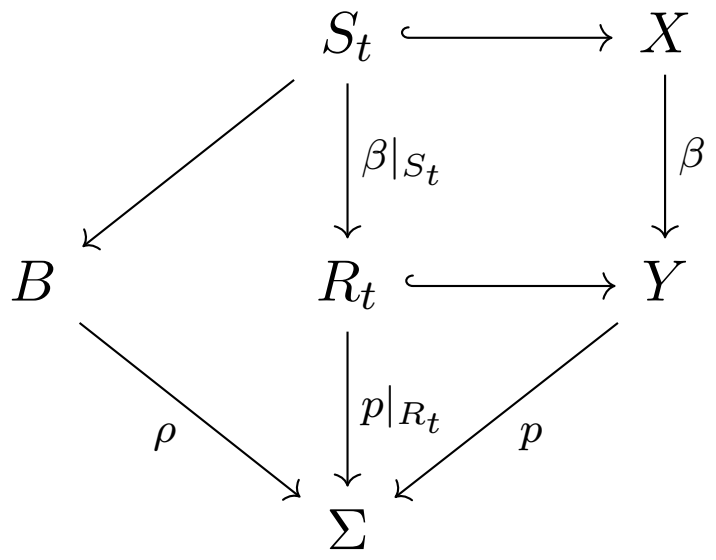
\[
\begin{tikzcd}[row sep=large,column sep=large]
 & S_t \arrow[dl]
       \arrow[d,"\beta|_{S_t}"]
       \arrow[r,hook]
 & X \arrow[d,"\beta"] \\
 B \arrow[dr,"\rho"']
 & R_t \arrow[d,"p|_{R_t}"]
       \arrow[r,hook]
 & Y \arrow[dl,"p"] \\
 & \Sigma &
\end{tikzcd}
\]
The morphism $\beta$ is the blowup of $Y$ at $p_1,\ldots,p_5$.
The surface $S_t$ is the blowup of $\Sigma$ at the eight
distinct points
\[
 c_1,\ldots,c_5,\rho(t),\rho(t'),\rho(t'').
\]
Blowing up first the five points $c_1,\ldots,c_5$ yields $B$,
whereas blowing up first the remaining three points yields
$R_t$. Since the centers are distinct, the two constructions
give the same surface $S_t$.

\subsection{Proof of Theorem~\ref{thm:five-fiber}}

Recall that $X=X_\Gamma^4$ is the blowup of $Y$ at the five
points constructed using $C_a$ and $C_b$. To prove that $Q_5$
is nef on $X$, we study intersections with the surfaces $S_t$
first away from the exceptional divisors of $\beta$
and then along them.

\begin{proof}
Recall that $u\in U$ is the third point of intersection
of the line $\overline{ab}$ with the cubic surface $B$.
Let $Z\subset X$ be an integral surface.
If $Z=S_u$, then by \eqref{eq:intersection}
\[
 Q_5\cdot[Z]=Q_5^2=\binom{4}{2}-5=1.
\]
If $Z\subset E_\nu$, then $[Z]=dE_{\nu,2}$ for some $d>0$,
and $Q_5\cdot[Z]=d$. We may therefore assume that neither case
occurs, and we show that $Z$ meets $S_t$ properly for general
$t\in U$.

We first study the intersection away from the exceptional
divisors of $\beta$.
The image $Z_0=\beta(Z)$ is an integral surface distinct
from $R_u$. Consider the finite subset
\[
 C=\{c_1,\ldots,c_5,\rho(a),\rho(b),\rho(u)\}\subset\Sigma.
\]

Let $t\in U\setminus\{u\}$. Then $t$, $t'$ and $t''$ are different
from $a$, $b$ and $u$: for instance, $t'\in\{b,u\}$ would force
$\overline{at}=\overline{ab}$ and hence $t\in\{a,b,u\}$,
a contradiction. Since $t,t',t''$ lie on no exceptional curve
of $\rho$, we have
$\rho(t),\rho(t'),\rho(t'')\notin C$, and
by Lemma~\ref{lem:surface-family}, these are precisely the
three centers of the blowup $p|_{R_t}\colon R_t\to\Sigma$.
Thus $R_t$ meets each fiber of $p$ over $C$ in exactly
one point. It therefore remains to study the intersection
of $R_t$ and $Z_0$ over $\Sigma\setminus C$.

We bound the dimension of the set of parameters $t\in U$
for which $R_t$ contains a given point $q=(c,z,w)$ of
$Z_0\setminus p^{-1}(C)$.
Recall that $[f_t]$ and $[g_t]$, defined in \eqref{eq:forms},
are the images of $t$ under the projections from $a$ and $b$,
respectively.
Since $R_t\subset V(f_t,g_t)$ by
Lemma~\ref{lem:surface-family}(i), we consider the incidence
\[
 \mathcal I=\bigl\{(t,q)\in U\times
 (Z_0\setminus p^{-1}(C)):\
 f_t(c;z)=g_t(c;w)=0\bigr\}.
\]
Since $\varphi_a\circ\rho$ and $\varphi_b\circ\rho$
are regular on $U$, the incidence $\mathcal I$ is closed
in $U\times(Z_0\setminus p^{-1}(C))$.
We claim that $\dim\mathcal I\leq2$. Since $\dim U=2$,
this implies that the general fiber of $\mathcal I\to U$
is finite or empty, and hence that $R_t\cap Z_0$ is finite
away from $p^{-1}(C)$ for general $t$.
The claim will therefore establish properness of the
intersection of $Z$ and $S_t$ away from the exceptional
divisors of $\beta$.

To prove the claim, we study the fibers of the second
projection
\[
 \mathcal I\longrightarrow Z_0\setminus p^{-1}(C).
\]
Fix a point $q=(c,z,w)$ in the target.
Its image under $p\colon Y\to\Sigma$ is
$c\in\Sigma\setminus C$.
Since the base loci of $V_z$ and $V_w$ project onto
subsets of $C$, neither $(c,z)$ nor $(c,w)$ belongs
to the corresponding base locus.
The members $[f]\in\PP(V_z)$ satisfying $f(c;z)=0$
form a line, since evaluation at $(c,z)$ defines
a nonzero linear condition on $V_z$.
By Lemma~\ref{lem:projection} and \eqref{eq:forms},
$[f_t]$ is the image of $t$ under projection from $a$.
Hence the condition $f_t(c;z)=0$ is equivalent to
$t\in\Pi_a$, where $\Pi_a\subset\PP^3_B$ is the plane
through $a$ corresponding to this line under the
projection.
Similarly, $g_t(c;w)=0$ is equivalent to $t\in\Pi_b$
for a plane $\Pi_b$ through $b$.

Thus the fiber over $q$ is naturally identified with
\[
 U\cap\Pi_a\cap\Pi_b.
\]
If the planes are distinct, their intersection is a line $L$
(see Figure~\ref{fig:five-incidence}, left).
It meets $B$ in at most three points unless it is contained
in $B$, in which case it is disjoint from $U$ by definition.
Thus the fiber over $q$ is finite.

If the planes coincide, the fiber over $q$ is identified
with $U\cap\Pi_a$ and has dimension at most one.
The common plane contains $\overline{ab}$ and hence $u$
(see Figure~\ref{fig:five-incidence}, right).
Consequently, $f_u(c;z)=g_u(c;w)=0$.
Since $c\neq\rho(u)$, the point $q$ does not belong to
the fiber $F_u=p^{-1}(\rho(u))$, and
Lemma~\ref{lem:surface-family}(i) implies that $q\in R_u$.

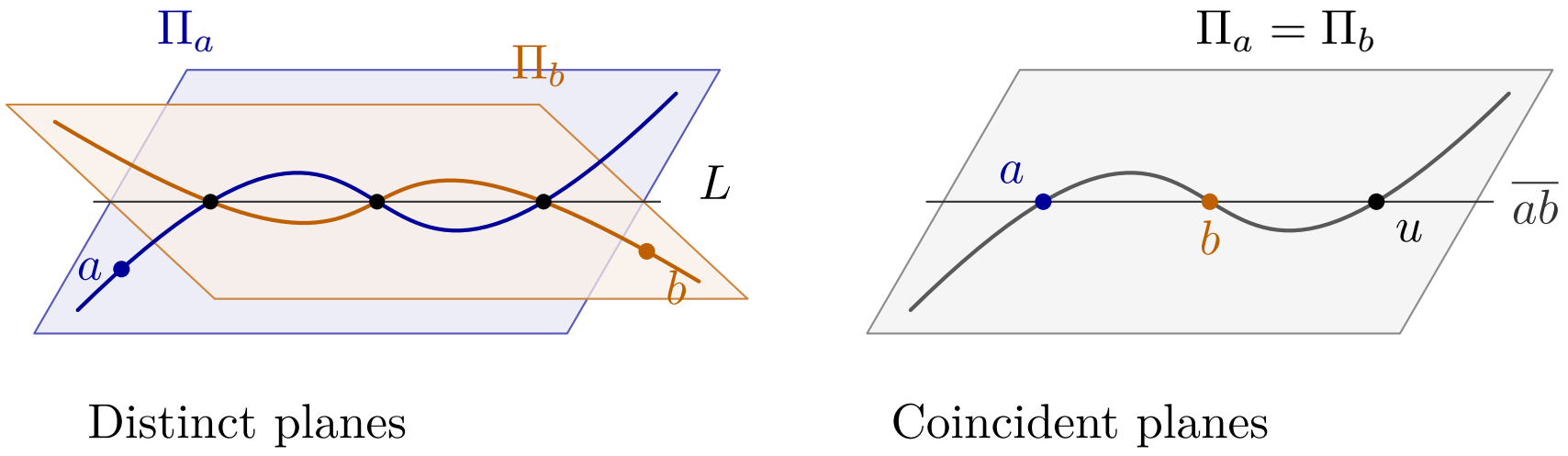
\begin{figure}[htbp]
\centering
\begin{tikzpicture}[line cap=round,line join=round,
 x={(1.2cm,0cm)},y={(.55cm,.95cm)},z={(-.75cm,.70cm)},
 every node/.style={font=\small}]
\colorlet{planea}{blue!60!black}
\colorlet{planeb}{orange!75!black}
\path[fill=planea!7,draw=planea!65]
 (-1.6,-1,0)--(1.6,-1,0)--(1.6,1,0)--(-1.6,1,0)--cycle;
\path[fill=planeb!10,fill opacity=.72,draw=planeb!75]
 (-1.6,0,-1)--(1.6,0,-1)--(1.6,0,1)--(-1.6,0,1)--cycle;
\draw[planea,thick]
 plot[domain=-1.42:1.42,samples=60,variable=\s]
 (\s,{.57*(\s^3-\s)},0);
\draw[planeb,thick]
 plot[domain=-1.42:1.42,samples=60,variable=\s]
 (\s,0,{-.57*(\s^3-\s)});
\draw[black!80] (-1.7,0,0)--(1.7,0,0);
\foreach \s in {-1,0,1}{
 \fill (\s,0,0) circle[radius=1.6pt];
}
\fill[planea] (-1.3,{.57*((-1.3)^3+1.3)},0)
 circle[radius=1.7pt] node[left] {$a$};
\fill[planeb] (1.3,0,{-.57*(1.3^3-1.3)})
 circle[radius=1.7pt] node[below right] {$b$};
\node[planea,above] at (-1.6,1,0) {$\Pi_a$};
\node[planeb,above] at (1.6,0,1) {$\Pi_b$};
\node[anchor=west,xshift=4pt,yshift=4pt] at (1.7,0,0) {$L$};
\node at (0,-1.7,0) {Distinct planes};
\begin{scope}[xshift=6cm]
\path[fill=black!4,draw=black!45]
 (-1.6,-1,0)--(1.6,-1,0)--(1.6,1,0)--(-1.6,1,0)--cycle;
\draw[black!65,thick]
 plot[domain=-1.42:1.42,samples=60,variable=\s]
 (\s,{.57*(\s^3-\s)},0);
\draw[black!80] (-1.7,0,0)--(1.7,0,0)
 node[right] {$\overline{ab}$};
\fill[planea] (-1,0,0)
 circle[radius=1.7pt] node[above left] {$a$};
\fill[planeb] (0,0,0)
 circle[radius=1.7pt] node[below] {$b$};
\fill (1,0,0)
 circle[radius=1.7pt] node[below right] {$u$};
\node[above] at (0,1,0) {$\Pi_a=\Pi_b$};
\node at (0,-1.7,0) {Coincident planes};
\end{scope}
\end{tikzpicture}
\caption{The plane sections of $B$ are shown schematically.
Left: the blue and orange curves represent $B\cap\Pi_a$
and $B\cap\Pi_b$; their common points lie on $L$.
Right: the common plane contains $u$, forcing $q\in R_u$.}
\label{fig:five-incidence}
\end{figure}

Thus the fibers of the projection of $\mathcal I$ to
$Z_0\setminus p^{-1}(C)$ are finite off $R_u$ and have
dimension at most one everywhere. Since $Z_0$ and $R_u$
are distinct integral surfaces, $\dim(Z_0\cap R_u)\leq1$.
It follows that $\dim\mathcal I\leq2$, proving the claim.

Finally, fix an exceptional divisor $E_\nu$ of $\beta$.
Since $R_t$ is smooth at $p_\nu$, the intersection
$S_t\cap E_\nu$ is the projectivized tangent space to $R_t$
at $p_\nu$, hence a line in $E_\nu$.
As $\dim(Z\cap E_\nu)\leq1$, it suffices to show that,
for general $t$, this line is not one of the finitely many
lines (if any) contained in $Z\cap E_\nu$.

Since $(c_\nu,z_\nu)$ is a reduced base point of $V_z$,
the local equations of its three generators form a regular
system of parameters at this point.
Viewed as local functions on $Y$, they form, together with
a local parameter of $\PP^1_w$ at $w_\nu$, a regular system
of parameters at $p_\nu$.
Consequently, the strict transforms of the three corresponding
divisors cut out three independent hyperplanes on
$E_\nu\simeq\PP^3$.
Thus the linear system induced by $V_z$ on $E_\nu$
has a single base point.
A general hyperplane of this system therefore contains none
of the lines in $Z\cap E_\nu$.
By Lemma~\ref{lem:projection} and \eqref{eq:forms}, the map
$t\mapsto[f_t]$ is the restriction to $U$ of projection from $a$.
This projection is dominant, so for general $t$ the hyperplane
cut out on $E_\nu$ by the strict transform of $V(f_t)$ has
this property.
Since this hyperplane contains $S_t\cap E_\nu$, the intersection
$S_t\cap Z\cap E_\nu$ is finite.
Thus $S_t$ meets $Z$ properly also along the exceptional
divisors of $\beta$.

Since $X$ is smooth, proper intersection gives, for general $t$,
\[
 Q_5\cdot[Z]=[S_t]\cdot[Z]\geq0.
\]
Thus $Q_5$ is nef on $X$. Lemma~\ref{lem:nef}
gives $\Eff_2(X)=\F_2(X)$.
Lemma~\ref{lem:specialization} gives the same equality for $X_5^4$.
\end{proof}

\section{Failure of fiber and linear generation}\label{sec:six}

We first give a non-nefness criterion in arbitrary dimension.
We then apply it to the blowup of $(\PP^1)^4$ at six points
and to that of $\PP^4$ at nine points. For any point blowup
of a smooth $n$-fold, we retain the notation $E_{i,j}$ for
the class of a $j$-plane in the exceptional divisor $E_i$.

\begin{proposition}\label{prop:intrinsic-jets}
Let $Y$ be a smooth projective variety of dimension $n$,
let $H$ be an ample Cartier divisor on $Y$, and let
$\pi\colon\widetilde Y\to Y$ be the blowup of distinct
points $p_1,\ldots,p_r$.
Let $1\leq k<n$, let $q\in N^k(Y)$ and let
$F\subseteq Y$ be an integral subvariety of dimension
$k+1$. Put
\[
 d=H^{k+1}\cdot F,\qquad
 C=q\cdot H\cdot F,\qquad
 \mu=\sum_{i=1}^r\mult_{p_i}F.
\]
If $\mu^k d>C^{k+1}>0$, then the class
\[
 Q=\pi^*q-\sum_{i=1}^r E_{i,n-k}
\]
is not nef.
\end{proposition}

\begin{proof}
By assumption, we can choose positive integers $\ell_0,m_0$ such
that $\lambda=\ell_0/m_0$ satisfies
\begin{equation}\label{eq:lambda}
 \left(\frac{\mu}{d}\right)^{1/(k+1)}
 <\lambda<\frac{\mu}{C}.
\end{equation}
For a positive integer $s$, put $\ell=s\ell_0$ and $m=sm_0$.
Let $\widetilde F$ be the strict transform of $F$
and put $b_i=\mult_{p_i}F$.
For each $p_i\in F$, the scheme-theoretic intersection
\[
 G_i=\widetilde F\cap E_i
\]
is the projectivized tangent cone of $F$ at $p_i$,
hence a $k$-dimensional subscheme of degree $b_i$ in
$E_i\simeq\PP^{n-1}$.
As a divisor on $\widetilde F$, each $G_i$ is the restriction
of $E_i$ and is therefore Cartier. Restricting
$\cO_{E_i}(-E_i)\simeq\cO_{\PP^{n-1}}(1)$ to $G_i$ gives
\[
 \cO_{G_i}(-G_i)\simeq\cO_{G_i}(-E_i)\simeq\cO_{G_i}(1).
\]
Set $G=\sum_{p_i\in F}G_i$ and denote by
$L$ the restriction of $\pi^*H$
to $\widetilde F$.
Since $\pi$ contracts each $G_i$ to a point,
$L$ restricts trivially to each $G_i$.
As the $G_i$ are disjoint, the above isomorphisms
give, for every $j\geq0$,
\[
 \cO_G(\ell L-jG)
 \simeq\bigoplus_{p_i\in F}\cO_{G_i}(-jG_i)
 \simeq\bigoplus_{p_i\in F}\cO_{G_i}(j).
\]
Thus, tensoring the exact sequence associated
with the effective Cartier divisor $G$ by
$\cO_{\widetilde F}(\ell L-jG)$,
we obtain the exact sequences
\[
0\longrightarrow
 \cO_{\widetilde F}(\ell L-(j+1)G)
 \longrightarrow
 \cO_{\widetilde F}(\ell L-jG)
 \longrightarrow
 \bigoplus_{p_i\in F}\cO_{G_i}(j)
 \longrightarrow 0.
\]
Passing to global sections and iterating for
$j=0,\ldots,m-1$, we obtain
\[
 h^0(\widetilde F,
      \cO_{\widetilde F}(\ell L-mG))
 \geq
 h^0(\widetilde F,\cO_{\widetilde F}(\ell L))
 -\sum_{p_i\in F}\sum_{j=0}^{m-1}
 h^0(G_i,\cO_{G_i}(j)).
\]
By pullback of sections and the Hilbert polynomial
of $F$, we have
\[
 h^0(\widetilde F,\cO_{\widetilde F}(\ell L))
 \geq h^0(F,\cO_F(\ell H))
 =\frac{d}{(k+1)!}\ell^{k+1}+O(\ell^k).
\]
On the other hand, since $G_i$ has dimension $k$
and degree $b_i$ in $\PP^{n-1}$, its Hilbert
polynomial gives
\[
 h^0(G_i,\cO_{G_i}(j))
 =\frac{b_i}{k!}j^k+O(j^{k-1}).
\]
Using $\sum_{j=0}^{m-1}j^k=m^{k+1}/(k+1)+O(m^k)$
and $\sum_i b_i=\mu$, we obtain
\[
 \sum_{p_i\in F}\sum_{j=0}^{m-1}
 h^0(G_i,\cO_{G_i}(j))
 =\frac{\mu}{(k+1)!}m^{k+1}+O(m^k).
\]
Combining the above estimates and using $\ell=\lambda m$,
we obtain
\[
 h^0(\widetilde F,\cO_{\widetilde F}(\ell L-mG))
 \geq\frac{d\lambda^{k+1}-\mu}{(k+1)!}\,m^{k+1}+O(m^k).
\]
By the lower bound in \eqref{eq:lambda},
we have $d\lambda^{k+1}>\mu$.
Recalling that $m=sm_0$,
we conclude that the right-hand side is positive
for $s\gg0$.
Thus the linear system $|\ell L-mG|$
contains an effective Cartier divisor $T$.
By construction, $T$ is linearly equivalent to the
restriction to $\widetilde F$ of the divisor
$\ell\pi^*H-m\sum_i E_i$ on $\widetilde Y$.
Since a general member of a sufficiently large
multiple of $H$ avoids the blown-up points, we have
$\pi^*H\cdot\widetilde F=\pi^*(H\cdot F)$.
Moreover, $E_i\cdot\widetilde F=G_i$ for each
$p_i\in F$, and $G_i$ has degree $b_i$ in $E_i$.
Hence the numerical class of $T$ in $\widetilde Y$ is
\[
 \begin{aligned}
 T
 &=\left(\ell\pi^*H-m\sum_iE_i\right)\cdot\widetilde F\\
 &=\ell\pi^*H\cdot\widetilde F-m\sum_{p_i\in F}G_i\\
 &=\ell\pi^*(H\cdot F)-m\sum_i b_iE_{i,k}.
 \end{aligned}
\]
The pullback of a positive-codimension class on $Y$
restricts to zero on each exceptional divisor.
Consequently, by \eqref{eq:intersection} and the projection
formula, we obtain
\[
 Q\cdot T=\ell C-m\mu=m(\lambda C-\mu)<0,
\]
where the last inequality follows from the upper
bound in \eqref{eq:lambda}.
\end{proof}
\begin{remark}
When $k=n-1$, we necessarily have $F=Y$, and hence
$d=H^n$, $C=q\cdot H$ and $\mu=r$.
In this case, the numerical condition becomes
\[
 r^{n-1}H^n>(q\cdot H)^n>0,
\]
and the proof reduces to the usual asymptotic
dimension count for linear systems with prescribed
multiplicities at the blown-up points.
\end{remark}

\begin{proof}[Proof of Theorem~\ref{thm:six-fiber}]
Let $Y=(\PP^1)^4$ and set $H=H_1+\cdots+H_4$.
By Lemma~\ref{lem:nef} it suffices to prove
that $Q_6$ is not nef. In fact, we will prove
this for any configuration of six distinct points.

For an integral divisor $F$ of multidegree
$(a_1,\ldots,a_4)$, put $A=\sum_i a_i$ and
$\mu=\sum_\nu\mult_{p_\nu}F$.
We use Proposition~\ref{prop:intrinsic-jets} with $k=2$ and
\[
 q=\sum_{i<j}H_{\{i,j\}}.
\]
Since $H_i^2=0$ for every $i$, we have
\[
 H^3=6\sum_{|I|=3}H_I,
 \qquad H^2=2q.
\]
It follows that $d=H^3\cdot F=6A$ and $C=q\cdot H\cdot F=3A$.
Thus the condition $\mu^2d>C^3>0$ is equivalent to
\[
 \frac{\mu}{A}>\frac{3}{\sqrt{2}}.
\]
Since $h^0(Y,\cO_Y(2,2,2,2))=81$, there exists an effective divisor
$D$ of multidegree $(2,2,2,2)$ having multiplicity at least three
at five of the points and at least two at the remaining point.
Indeed, these conditions impose at most
\[
 5\binom{6}{4}+\binom{5}{4}=80
\]
linear conditions. The total multiplicity of $D$ is at least $17$.
To apply the criterion to an integral component, write
$D=\sum_j n_jF_j$ with $F_j$ integral and $n_j>0$.
Let $A_j,\mu_j$ denote the corresponding quantities for $F_j$. By
additivity of multidegrees and multiplicities,
\[
 \sum_j n_j A_j=8,\qquad \sum_j n_j\mu_j\geq17.
\]
Since every $A_j>0$, some component satisfies
\[
 \frac{\mu_j}{A_j}\geq\frac{17}{8}>\frac{3}{\sqrt{2}}.
\]
By Proposition~\ref{prop:intrinsic-jets}, the class
$Q_6$ is not nef, and this concludes the proof.
\end{proof}

\begin{remark}
For $r>6$, the morphism $X_r^4\to X_6^4$ forgetting the last
$r-6$ blowups sends fiber generators to classes in the fiber
cone. Every integral surface on $X_6^4$ is the pushforward
of its strict transform on $X_r^4$. Hence failure of fiber
generation for six points
implies failure of fiber generation for every
$r\geq6$.
Together with Theorems~\ref{thm:fiber} and
\ref{thm:five-fiber}, this gives
\[
 \Eff_2(X_r^4)=\F_2(X_r^4)
 \quad\Longleftrightarrow\quad r\leq5.
\]
The question of whether $\Eff_2(X_6^4)$
is polyhedral remains open.
\end{remark}

For blowups of projective space, the analogous question concerns
generation by classes of strict transforms of linear spaces and
by exceptional linear spaces. The same argument gives a negative
answer to \cite[Question~4.9]{CLO}.

\begin{corollary}\label{cor:nine-points}
Let $Y_r$ be the blowup of $\PP^4$ at $r$ very
general points. Then $\Eff_2(Y_r)$ is linearly
generated if and only if $r\leq8$.
\end{corollary}

\begin{proof}
By \cite[Theorem~4.6]{CLO}, the cone $\Eff_2(Y_r)$
is linearly generated for $r\leq8$.
By pushforward, it suffices to prove failure of
linear generation for $r=9$.
Let $H$ denote the hyperplane class on $\PP^4$ and its pullback
to $Y_9$. Consider the class
\[
 Q=3H^2-\sum_{\nu=1}^9E_{\nu,2}.
\]
By \cite[Lemma~2.6]{CLO}, it suffices to prove
that $Q$ is not nef.

For an integral hypersurface $F\subset\PP^4$
of degree $A$, put $\mu=\sum_\nu\mult_{p_\nu}F$.
We use Proposition~\ref{prop:intrinsic-jets} with $k=2$ and
$q=3H^2$. In this case
\[
 d=H^3\cdot F=A,\qquad
 C=q\cdot H\cdot F=3A.
\]
Thus the condition $\mu^2d>C^3>0$ is equivalent to
\[
 \frac{\mu}{A}>3\sqrt{3}.
\]
Since $h^0(\PP^4,\cO_{\PP^4}(5))=126$, there exists
an effective hypersurface $D$ of degree five having
multiplicity at least three at eight of the points
and at least two at the remaining point.
Indeed, these conditions impose at most
\[
 8\binom{6}{4}+\binom{5}{4}=125
\]
linear conditions. Thus $\sum_\nu\mult_{p_\nu}D\geq26$.
Write
$D=\sum_j n_jF_j$ with $F_j$ integral and $n_j>0$,
and let $A_j,\mu_j$ denote the corresponding quantities
for $F_j$. By additivity of degrees and multiplicities,
\[
 \sum_j n_jA_j=5,\qquad
 \sum_j n_j\mu_j\geq26.
\]
Since every $A_j>0$, some component satisfies
\[
 \frac{\mu_j}{A_j}\geq\frac{26}{5}>3\sqrt{3}.
\]
By Proposition~\ref{prop:intrinsic-jets}, the class
$Q$ is not nef, and this concludes the proof.
\end{proof}

\begin{remark}
The preceding corollary also gives a negative
answer to the more general
\cite[Question~4.3]{CLO}. It does not settle the
polyhedrality of $\Eff_2(Y_9)$.
\end{remark}

\begin{remark}
The cases $r=6$ and $r=9$ are borderline for the asymptotic
count with equal prescribed multiplicities. A divisor of
multidegree $(e,e,e,e)$ on $(\PP^1)^4$ (resp.\ a hypersurface of
degree $e$ in $\PP^4$) with multiplicity at least $m$ at each of
$r$ given points exists whenever
\[
 r\binom{m+3}{4}<(e+1)^4
 \qquad\left(\text{resp. }r\binom{m+3}{4}<\binom{e+4}{4}\right).
\]
As $e\to\infty$, we can choose $m$ so that $m/e$ approaches
$(24/r)^{1/4}$ (resp.\ $r^{-1/4}$) from below.
Writing $A=4e$ (resp.\ $A=e$) and denoting the total multiplicity
by $\mu$, we have $\mu/A\geq rm/A$. This lower bound tends to
$r^{3/4}24^{1/4}/4$ (resp.\ $r^{3/4}$).
For $r=6$ (resp.\ $r=9$) the limit is exactly the threshold
$3/\sqrt{2}$ (resp.\ $3\sqrt{3}$), so the leading terms alone
do not give the strict inequality we need. The low-degree divisors
used above give the stronger bounds $17/8$ and $26/5$, respectively.
\end{remark}


\begin{thebibliography}{99}

\bibitem{BU}
G.~Bini and L.~Ugaglia,
\emph{Cones of cycles on blowups of $(\PP^1)^n$},
Collectanea Mathematica \textbf{77} (2026), 295--308.
\href{https://doi.org/10.1007/s13348-025-00469-9}
{doi:10.1007/s13348-025-00469-9}.

\bibitem{CLO}
I.~Coskun, J.~Lesieutre and J.~C.~Ottem,
\emph{Effective cones of cycles on blowups of projective space},
Algebra \& Number Theory \textbf{10} (2016), no.~9, 1983--2014.
\href{https://doi.org/10.2140/ant.2016.10.1983}
{doi:10.2140/ant.2016.10.1983}.

\bibitem{BC}
I.~Bauer and F.~Catanese,
\emph{$\mathfrak{S}_5$-equivariant syzygies for the Del Pezzo
surface of degree 5},
Rend. Circ. Mat. Palermo (2)
\textbf{70} (2021), 97--120.
\href{https://doi.org/10.1007/s12215-020-00483-9}
{doi:10.1007/s12215-020-00483-9}.

\bibitem{BDP}
M.~C.~Brambilla, O.~Dumitrescu and E.~Postinghel,
\emph{Weyl cycles on the blow-up of $\PP^4$ at eight points},
in \emph{The Art of Doing Algebraic Geometry},
Springer, 2023, pp.~1--21.
\href{https://doi.org/10.1007/978-3-031-11938-5_1}
{doi:10.1007/978-3-031-11938-5\_1}.

\bibitem{CC}
D.~Chen and I.~Coskun,
\emph{Extremal higher codimension cycles on moduli spaces
of curves},
Proc. Lond. Math. Soc. (3)
\textbf{111} (2015), no.~1, 181--204.
\href{https://doi.org/10.1112/plms/pdv029}
{doi:10.1112/plms/pdv029}.

\bibitem{DELV}
O.~Debarre, L.~Ein, R.~Lazarsfeld and C.~Voisin,
\emph{Pseudoeffective and nef classes on abelian varieties},
Compos. Math. \textbf{147} (2011), no.~6, 1793--1818.
\href{https://doi.org/10.1112/S0010437X11005227}
{doi:10.1112/S0010437X11005227}.

\bibitem{FL}
M.~Fulger and B.~Lehmann,
\emph{Positive cones of dual cycle classes},
Algebraic Geometry \textbf{4} (2017), no.~1, 1--28.
\href{https://doi.org/10.14231/AG-2017-001}
{doi:10.14231/AG-2017-001}.

\bibitem{EH}
D.~Eisenbud and J.~Harris,
\emph{The Geometry of Schemes},
Graduate Texts in Mathematics, vol.~197,
Springer, 2000.

\bibitem{FMSS}
W.~Fulton, R.~MacPherson, F.~Sottile and B.~Sturmfels,
\emph{Intersection theory on spherical varieties},
J. Algebraic Geom. \textbf{4} (1995), 181--193.

\bibitem{Har}
J.~Harris,
\emph{Algebraic Geometry: A First Course},
Graduate Texts in Mathematics, vol.~133,
Springer, 1992.

\bibitem{LM}
A.~Laface and J.~Moraga,
\emph{Linear systems on the blow-up of $(\PP^1)^n$},
Linear Algebra Appl. \textbf{492} (2016), 52--67.
\href{https://doi.org/10.1016/j.laa.2015.11.009}
{doi:10.1016/j.laa.2015.11.009}.

\bibitem{PPS}
N.~Pintye and A.~Prendergast-Smith,
\emph{Effective cycles on some linear blowups of
projective spaces},
Nagoya Math. J. \textbf{243} (2021), 243--262.
\href{https://doi.org/10.1017/nmj.2019.41}
{doi:10.1017/nmj.2019.41}.

\end{thebibliography}
\end{document}